\documentclass[11pt,reqno]{amsart}
\usepackage[colorlinks=true,allcolors=blue]{hyperref}
\usepackage{color}
\usepackage{amsmath, amssymb, amsthm}

\usepackage{mathrsfs}
\usepackage{mathtools}
\usepackage{fullpage}
\usepackage[noadjust]{cite}
\usepackage{graphics}
\usepackage{pifont}
\usepackage{tikz}
\usepackage{tikz-cd}
\usepackage{bbm}
\usepackage[T1]{fontenc}

\usetikzlibrary{arrows.meta}

\usepackage{environ}
\usepackage{framed}
\usepackage{url}
\usepackage[linesnumbered,ruled,vlined]{algorithm2e}
\usepackage[noend]{algpseudocode}
\usepackage[labelfont=bf]{caption}
\usepackage{cite}
\usepackage{framed}
\usepackage[framemethod=tikz]{mdframed}
\usepackage{appendix}
\usepackage{graphicx}
\usepackage[textsize=tiny]{todonotes}
\usepackage{tcolorbox}
\usepackage{enumerate}
\usepackage[shortlabels]{enumitem}
\allowdisplaybreaks[1]

\apptocmd{\sloppy}{\hbadness 10000\relax}{}{} 

\usepackage[final]{showkeys} 

\colorlet{refkey}{orange!20}
\colorlet{labelkey}{blue!30}

\renewcommand{\Re}{\operatorname{Re}}
\renewcommand{\Im}{\operatorname{Im}}

\numberwithin{equation}{section}
\newtheorem{theorem}{Theorem}[section]
\newtheorem{proposition}[theorem]{Proposition}
\newtheorem{lemma}[theorem]{Lemma}

\newtheorem*{sym-lem-rpt}{Lemma \ref{lem:symmetrization}}

\newtheorem*{question*}{Question}

\theoremstyle{definition}

\newtheorem*{definition*}{Definition}

\theoremstyle{remark}

\newcounter{step}

\renewcommand{\le}{\leqslant}
\renewcommand{\ge}{\geqslant}
\renewcommand{\leq}{\leqslant}
\renewcommand{\geq}{\geqslant}

\newcommand\Z{\mathbf{Z}}

\newcommand\C{\mathbf{C}}

\newcommand\F{\mathbf{F}}

\newcommand\E{\mathbf{E}}

\newcommand{\legendre}[2]{\left(\frac{#1}{#2}\right)}

\allowdisplaybreaks

\newcommand{\md}[1]{\ensuremath{\,(\textup{mod}\, #1)}}

\title{Sums of four squares of primes}
\author{Ben Green}
\address{Mathematical Institute, Andrew Wiles Building, Radcliffe Observatory Quarter, Woodstock Rd, Oxford OX2 6QW, UK}
\email{ben.green@maths.ox.ac.uk}

\author{Sarah Peluse}
\address{Department of Mathematics, Stanford University, 450 Jane Stanford Way, Building 380, Stanford, CA 94305, USA}
\email{speluse@stanford.edu}

\begin{document}

\begin{abstract}
  We show that every sufficiently large $N \equiv 4 \md{24}$ may be written as $p_1^2 + p_2^2 + p_3^2 + p_4^2$.
\end{abstract}

\thanks{SP was partially supported by NSF grant DMS-2516641, a
Sloan Research Fellowship, and a Packard Fellowship.}

\maketitle
\setcounter{tocdepth}{1}
\tableofcontents

\section*{AI declaration}
The proof was generated by ChatGPT-6.2 Astra\footnote{A related proof was found simultaneously by Ding, Li, Liu, Sun and Zhao \cite{DLLSZ}.}. The manuscript is human-written.

\section{Introduction}\label{sec:intro}

We prove the following result.

\begin{theorem}\label{mainthm}
Let $N \equiv 4 \md{24}$ be a sufficiently large positive integer. Then we may write $N = p_1^2 + p_2^2 + p_3^2 + p_4^2$, with the $p_i$ all prime.    
\end{theorem}
We note that the representations we find are somewhat special (with $p^2_1 + p^2_2$ and $p^2_3 + p^2_4$ having abnormally many prime factors) and so the method does not lead to an asymptotic, or even a lower bound of the right order of magnitude. It does lead to a lower bound of $\gg N(\log N)^{-C}$ representations, for some absolute $C > 0$, via minor modifications and additional arguments that we shall indicate at the end of the paper (Section \ref{sec4}).

We give a sketch of the proof of Theorem \ref{mainthm} now. Set $k := \lceil C_0 \log \log N\rceil$ for some large constant $C_0$ to be specified later. Fix coprime integers $D, D'$ satisfying the following:

\begin{enumerate}
    \item $D, D'$ are coprime and $(DD', N) = 1$;
 \item each of $D$, $D'$ is a product of $k$ distinct primes $p$, each of which is congruent to $1 \md{4}$ and at least $(\log N)^{10}$; and
 \item $D, D' \le \exp((\log N)^{o(1)})$.
\end{enumerate}
For each prime $p$ occurring in either $D$ or $D'$, we can factor $p = \pi_p \overline{\pi}_p$ into a product of conjugate irreducibles in $\Z[i]$. We denote 
\[ \mathscr{S}_D := \Big\{ \prod_{p \mid D} \gamma_p : \gamma_p \in \{ \pi_p, \overline{\pi}_p\} \text{ for all }p\mid D \Big\},\] and define $\mathscr{S}_{D'}$ similarly. Observe that if $\alpha \in \mathscr{S}_D$ then $|\alpha|^2 = D$, and similarly for $D'$. Note that we have $|\mathscr{S}_D| = 2^k$, and no two elements of $\mathscr{S}_D$ are associates in $\Z[i]$. 

We now make the following observation. Suppose that $\alpha \in \mathscr{S}_{D}$, $\alpha' \in \mathscr{S}_{D}$, and that $u,u' \in \Z[i]$ satisfy
\begin{equation}\label{quad-form-equation} D |u|^2 + D'|u|^2 = N. \end{equation}
Setting $x_1 = \Re (\alpha u)$, $x_2 = \Im(\alpha u)$, $x_3 = \Re(\alpha' u')$, and $x_4 = \Im(\alpha' u')$, so that
\[ x_1 + ix_2 = \alpha u, \quad x_3 + i x_4 = \alpha' u',\]
then $x_1^2 + x_2^2 + x_3^2 + x_4^2 = N$. We have the freedom to choose $\alpha$ and $\alpha'$, and there are $2^{2k}$ choices, which is a large power of $\log N$ (if $C_0$ is large). This makes an averaging strategy attractive. 

Set $M := \lfloor \sqrt{N}\rfloor$ and consider the operator
\[ T(f_1, f_2, f_3, f_4) := \E_{\alpha \in \mathscr{S}_D, \alpha' \in \mathscr{S}_{D'}} \sum_{\substack{u, u' \\ D|u|^2 + D' |u'|^2 = N}} f_1(\Re (\alpha u)) f_2 (\Im (\alpha u)) f_3(\Re (\alpha' u')) f_4 (\Im (\alpha' u')),\] which performs the average over $\alpha, \alpha'$ just described, weighted by functions $f_1,f_2,f_3,f_4 : [M] \rightarrow \C$. The key new idea of the paper is that this operator enjoys a kind of `generalised von Neumann theorem' and is controlled by the Gowers $U^3[M]$-norm. The argument is quite reminiscent of the one for the `Type I sums' in the first author's joint paper with Sawhney \cite[Proposition 4.2]{green-sawhney}, and indeed we refer the reader to Section 4.2 of that paper for the relevant definitions of Gowers norms. Here is the precise formulation.

\begin{proposition}\label{gvn-nonlinear}
Set $M := \lfloor \sqrt{N}\rfloor$. Let $f_1, f_2, f_3, f_4 : [M] \rightarrow \C$ be $1$-bounded functions. Consider the operator
\[ T(f_1, f_2, f_3, f_4) := \E_{\alpha \in \mathscr{S}_D, \alpha' \in \mathscr{S}_{D'}} \sum_{\substack{u, u' \\ D|u|^2 + D' |u'|^2 = N}} f_1(\Re (\alpha u)) f_2 (\Im (\alpha u)) f_3(\Re (\alpha' u')) f_4 (\Im (\alpha' u')).\]
Then for each $j = 1,2,3,4$, we have
\[ |T(f_1,f_2,f_3,f_4)| \ll \frac{N(\log N)^{O(1)}}{D D'} \Big(2^{-k/2} + (DD')^{O(1)} \Vert f_j \Vert^{1/2}_{U^3[M]}    \Big).\]
\end{proposition}
We give the (fairly straightforward) proof of this in Section \ref{gvn-sec}.

With this in hand, the rest of the strategy is well-known to experts.  What we want is a lower bound on $T(\Lambda,\Lambda, \Lambda,\Lambda)$, where $\Lambda$ is the von Mangoldt function. To obtain this, we introduce a proxy $\Lambda^{\sharp}$, which we can take to be the Cram\'er model as in \cite[Equation (1.6)]{green-sawhney} (and other papers cited there). Specifically, we take
\[ \Lambda^{\sharp}(n) := \frac{W}{\phi(W)} 1_{(n, W) = 1},\] where $W = \prod_{p \le w} p$ with $w := \exp ((\log N)^{1/10})$ (say). We then have the following key estimate from the literature.

\begin{proposition}\label{prop13}
With $\Lambda^{\sharp}$ as above, we have
\[ \Vert \Lambda - \Lambda^{\sharp} \Vert_{U^3[M]} \ll \exp(-(\log N)^{\kappa})\] for some absolute $\kappa > 0$. 
\end{proposition}
\begin{proof}
This is essentially \cite[Proposition 4.6]{MTW}, except that now we know there are no Siegel zeros, one may replace the `Siegel model' $\tilde\Lambda_W$ considered in that paper with the Cram\'er model we are working with here. We remark that the required inverse theorem for the Gowers $U^3$-norm (with quasipolynomial bounds) is given in \cite[Theorem 8]{leng-quadratic}, where the key ingredient is the work of Sanders \cite{sanders-bogolyubov}. It is considerably easier than the general $U^s$-norm case \cite{LSS}.
\end{proof}

To compete the proof of Theorem \ref{mainthm}, we decompose
\[ T(\Lambda,\Lambda,\Lambda,\Lambda) = T(\Lambda^{\sharp},\Lambda^{\sharp},\Lambda^{\sharp},\Lambda^{\sharp}) + (\mbox{fifteen terms})\] where each of the fifteen terms involves at least one copy of $\Lambda - \Lambda^{\sharp}$. By Propositions \ref{gvn-nonlinear} and \ref{prop13} and bounds on $D, D'$, each of these fifteen terms is $o(N/(DD'))$. Note here that both $\Lambda$ and $\Lambda^{\sharp}$ are pointwise bounded by $\log N$, so we may apply Proposition \ref{gvn-nonlinear} after dividing all functions through by $\log N$. 

The contribution to $T(\Lambda,\Lambda,\Lambda,\Lambda)$ from proper prime powers is easily shown to be negligible.  To finish the argument, it therefore suffices to establish the following `local' estimate.

\begin{proposition}\label{prop14}
If $N \equiv 4 \md{24}$, we have 
\[T(\Lambda^{\sharp},\Lambda^{\sharp},\Lambda^{\sharp},\Lambda^{\sharp}) \gg \frac{N}{DD'}.\]
\end{proposition}
It is completely standard to experts that one should be able to use a Brun sieve type argument to obtain an asymptotic for the LHS of the form $(c + o(1))N\prod_{p} \beta_p(N, D, D')$, where the $\beta_p$ are certain local Euler factors, provided one has relevant distributional information on progressions with small modulus. For our purposes, the following will be sufficient.

\begin{proposition}\label{prop15}
Let $N$ be a positive integer. Let $q$ be squarefree, and let $\mathbf{a} \in (\Z/q\Z)^4$. Then
\[ \# \{ \mathbf{x} \in \Z^4 : |\mathbf{x}|^2 = N, \, \mathbf{x} \equiv \mathbf{a} \md{q} \} = \pi^2 N \mathfrak{S}(N,q,a) + O(q^{O(1)} N^{1 - \delta}).\] Here, the singular series $\mathfrak{S}(N,q,a)$ is given as a product $\prod_p \sigma_p (N;q,\mathbf{a})$ of local densities\[ \sigma_p(N;q,\mathbf{a}) = \lim_{t \rightarrow \infty} p^{-3t} \# \big\{ \mathbf{x} \in (\Z/p^t \Z)^4; x_1^2 + x_2^2 + x_3^2 + x_4^2 \equiv N \md{p^t}, \, \mathbf{x} \equiv \mathbf{a} \md{(p,q)}\big\}.\]
\end{proposition}
The proof of this proposition follows a well-trodden path and may be established either via Kloosterman's refinement of the circle method or via modular forms (see, e.g.,~\cite{BrudernFouvry1994} or~\cite{Sardari2019}).

The deduction of Proposition \ref{prop14} via the Brun sieve and various local estimates is given in Section \ref{local-sec}.

\subsection*{Previous work} Hua \cite{hua} famously proved in 1938 that every large $N \equiv 5 \md{24}$ can be written as $p_1^2 + p_2^2 + p_3^2 + p_4^2 + p_5^2$.

Previous work on the four primes squares problem has centred around approximations to the desired statement of two different types.

First, one may try to find representations of $N$ as $x_1^2 + x_2^2 + x_3^2 + x_4^2$ in which some of the variables are prime or almost prime~\cite{BrudernFouvry1994,HeathBrownTolev2003}. An extremely recent paper in this line is \cite{yu-chen-sun}, which in fact appeared on the arXiv while we were completing this work. In their paper, Sun shows that if $N \equiv 4 \md{24}$ then there is a representation as a sum of four squares with $x_1, x_2$ prime and $x_3, x_4$ almost prime (that is, a product of $O(1)$ primes). This work seems to contain an idea quite related to the one here (consideration of a product of $\sim C_0 \log \log N$ primes congruent to $1 \md{4}$, which the author calls $H$ and we call $D, D'$. However, Sun then proceeds using a half-dimensional sieve argument instead of the Gowers norm techniques featuring here. 

Like us, Sun does not get an asymptotic formula. Such formulae are known for weaker variants of the problem such as writing $N = p_1^2 + p_2^2 + x_3^2 + x_4^2$ with $x_3, x_4$ unconstrained, a result which is proven by Plaksin \cite{plaksin}. Sun mentions the Cardiff thesis of Shields \cite{shields} as containing this result, though the authors have not personally seen a copy of this work.

We refer to the introduction of \cite{yu-chen-sun} for a summary of further earlier work in this direction.

Another line of work is connected with exceptional set estimates for the number of $N \le X$, $N \equiv 4 \md{24}$, which are not the sum of four prime squares. The current record is $\ll X^{11/32}$, due to Kumchev and Zhao \cite{kumchev-zhao}, who give a nice overview of earlier work on this topic.

\section{A generalised von Neumann theorem}\label{gvn-sec}

We begin the proof of Proposition \ref{gvn-nonlinear}. It suffices to handle the case $j = 1$ (say); the others are essentially identical. Write $r(n)$ for the number of representations of $n$ as a sum of two squares. Temporarily write 
\[ F(u) :=  \E_{\alpha \in \mathscr{S}_D} f_1(\Re(\alpha u)) f_2 (\Im (\alpha u)).\]
Then we have
\begin{align*}
T(f_1, f_2,f_3,f_4) &= \sum_{\substack{u\in \mathbf{Z}[i] \\ D|u|^2\equiv N\md{D'}}}F(u)\sum_{\substack{u'\in\mathbf{Z}[i]\\ D'|u'|^2=N-D|u|^2}}\mathbf{E}_{\alpha'\in \mathscr{S}_{D'}}f_3(\Re(\alpha'u'))f_4(\Im(\alpha'u')) \\
&\ll \sum_{\substack{u \in \Z[i] \\ D|u|^2 \equiv N \md{D'}}} |F(u)| r \big( \frac{N - D |u|^2}{D'} \big).
\end{align*}
By the Cauchy--Schwarz inequality, we then have
\[ |T(f_1, f_2, f_3, f_4)|^2 \ll \Big( \sum_{\substack{u \in \Z[i] \\ D|u|^2 \equiv N \md{D'}}} |F(u)|^2 \Big) \Big( \sum_{\substack{n,n'\geq 0 \\ Dn + D'n' = N}} r(n) r(n')^2  \Big).\]
By standard estimates for divisor functions (see \eqref{main-appa-bd} in Appendix \ref{appA}) the second factor can be bounded by $\ll \frac{N}{DD'} (\log N)^7$, and so we obtain
\[ |T(f_1, f_2, f_3, f_4)|^2 \ll (\log N)^{7} \frac{N}{D D'} \sum_{\substack{u \in \Z[i] \\ D|u|^2 \equiv N \md{D'}}} |F(u)|^2 .\]
Opening up the square gives
\[ |T(f_1, f_2, f_3, f_4)|^2 \ll (\log N)^{7} \frac{N}{D D'} \E_{\alpha, \alpha' \in \mathscr{S}_D} \!\!\!\!\!\!\!\!\sum_{\substack{u \in \Z[i] \\ D|u|^2 \equiv N \md{D'}}} \!\!\!\!\!\!\!\!\! f_1(\Re(\alpha u)) f_2 (\Im (\alpha u)) \overline{f_1(\Re(\alpha' u))}\overline{ f_2 (\Im (\alpha' u))} .\]
It therefore suffices to show that 
\begin{align}\nonumber
\E_{\alpha, \alpha' \in \mathscr{S}_D} \sum_{\substack{u \in \Z[i] \\ D|u|^2 \equiv N \md{D'}}} f_1(\Re(\alpha u)) & f_2 (\Im (\alpha u)) \overline{f_1(\Re(\alpha' u))}\overline{ f_2 (\Im (\alpha' u))} \\ & \ll \frac{N (\log N)^{O(1)}}{DD'} \big( 2^{-k}  + (DD')^{O(1)} \Vert f_1 \Vert_{U^3[M]} \big).\label{suff-to-show}\end{align}

We first consider the contribution from the diagonal terms $\alpha = \alpha'$, which we claim is bounded by $\ll 2^{-k} N/(DD')$ (and hence by the first term in \eqref{suff-to-show}). The contribution from these diagonal terms is
\[ 2^{-2k} \sum_{\alpha \in \mathscr{S}_D} \sum_{\substack{u \in \Z[i] \\ D|u|^2 \equiv N \md{D'}}} |f_1(\Re(\alpha u))|^2| f_2 (\Im (\alpha u)) |^2.\]
For each fixed $\alpha$, the sum is supported where $1 \le \Re(\alpha u), \Im(\alpha u) \le M$, which means $|u|^2 \le 2N/D$. Bounding $f_1, f_2$ trivially by $1$, each such term is therefore bounded above by
\[ \# \big\{ u \in \Z[i] : |u|^2 \le 2N/D,\, D |u|^2 \equiv N \md{D'}\big\}.\]
Let $p \mid D'$. Since $p \equiv 1 \md{4}$, the equation $a^2 + b^2 \equiv D^{-1} N \md{p}$ has exactly $p-1$ solutions (by factoring the left-hand side as $(a+ \sqrt{-1} b)(a - \sqrt{-1} b)$, where $\sqrt{-1}$ denotes a square root of minus 1 in $\F_p$). It follows that there are $\phi(D') \le D'$ admissible residue classes for $u$ modulo $D'$, each of which contains $\ll \frac{N}{D (D')^2}$ points in the relevant box. Thus, the contribution from each fixed $\alpha$ is $\ll \frac{N}{DD'}$, and the claimed bound for the diagonal terms follows.

Now consider the contribution of an off-diagonal term $\alpha \ne \alpha'$ to \eqref{suff-to-show}. We claim that each individual sum
\[ E_{\alpha, \alpha'} := \sum_{\substack{u \in \Z[i] \\ D|u|^2 \equiv N \md{D'}}} f_1(\Re(\alpha u)) f_2 (\Im (\alpha u)) \overline{f_1(\Re(\alpha' u))}\overline{ f_2 (\Im (\alpha' u))} \] is bounded by 
\[ \ll N(DD')^{O(1)} (\log N)^{O(1)} \Vert f_1 \Vert_{U^3[M]}.\] 
Write $\alpha = a + ib$, $\alpha' = a' + ib'$, and $u = x + iy$. Then 
\begin{equation}\label{eaa} E_{\alpha, \alpha'}  = \sum_{|x|,|y| \le 2M} 1_{\Omega}(x,y) f_1(ax - by) f_2(bx + ay) \overline{f_1(a'x - b' y)}\overline{f_2(b'x + a'y)},\end{equation} where we define the functions $f_i$ to be zero outside of the range $[M]$, and the set $\Omega$ is defined by 
\[ \Omega := \{ (x, y) :  D(x^2 + y^2) \equiv N \md{D'}\}.\]
The cutoff $1_{\Omega}$ is essentially harmless, being periodic mod $D'$. Viewing it as a function on $(\Z/D'\Z)^2$, we have the Fourier expansion
\[ 1_{\Omega}(x,y) = \sum_{r, r' \in \Z/D'\Z} c_{r,r'} e\big(-\frac{x r + y r'}{D'}\big),\] with $\sum_{r,r'} |c_{r,r'}|  \ll D'$ (as $\|\widehat{1_\Omega}\|_{\ell^1((\Z/D'\Z)^2)}\leq D'\|\widehat{1_\Omega}\|_{\ell^2((\Z/D'\Z)^2)}\leq D'$ by Parseval's identity). We therefore have
\begin{equation}\label{eq:linear} 
E_{\alpha, \alpha'} \ll D' \sup_{r,r'}\Big|\sum_{|x|,|y| \le 2M}  f_1(ax - by) f_2(bx + ay) \overline{f_1(a'x - b' y)}\overline{f_2(b'x + a'y)} e\big(-\frac{x r + y r'}{D'}\big)\Big|.
\end{equation}

The four forms here are pairwise non-proportional, since $\alpha$ and $\alpha'$ are not associate elements of $\Z[i]$. It is then a result of `generalised von Neumann type' that such a sum is bounded by $\ll N (D D')^{O(1)}\Vert f_1 \Vert_{U^3[M]}$. 

We give some details of the (standard) argument. This is best carried out by embedding into a cyclic group $\Z/Q\Z$ for some auxilliary prime $Q \sim C MD^{1/2}$ where $C$ is a large constant. Indeed, for each fixed $r,r'\in\mathbf{R}$, we may (as the forms are pairwise non-proportional) absorb the phase into $f_2$ and $\overline{f_2}$, writing 
\begin{equation*}
    f'_2(z):=f_2(z)e(\theta z)\qquad\text{and}\qquad f''_2(z):=f_2(z)e(-\theta'z),
\end{equation*}
which are both $1$-bounded, where $\theta, \theta'\in\mathbf{R}$ are the solutions to the system of linear equations $b\theta +b'\theta'=-r/D'$, $a\theta +a'\theta' =-r'/D'$,
so that the sum inside of the supremum in~\eqref{eq:linear} equals
\begin{equation}\label{complex-2-avg}
    \sum_{x,y\in\Z}  1_{|x|,|y|\leq 2M}f_1(ax - by) f'_2(bx + ay) \overline{f_1(a'x - b' y)}\overline{f''_2(b'x + a'y)}.
\end{equation}
Now view $f_1, f'_2,f''_2$ as functions on $\Z/Q\Z$ by extending them to be zero outside of the domain $\{1,\dots, M\} \md{Q}$. This choice of $Q$ is large enough to prevent wraparound (using that $|\alpha|^2,|\alpha'|^2=D$). Moreover, the forms $ax - by$, $bx + ay$, $a'x - b' y$ and $b' x + a' y$ remain pairwise non-proportional when considered modulo $Q$, because the relevant determinants are non-zero in $\Z$, and bounded by $O(D)$ in absolute value, which is much smaller than $Q$. 

The cutoff $1_{|x|, |y| \le 2M}$ has a Fourier expansion \[ \sum_{r,r' \in \Z/Q\Z} c_{r,r'} e\big( \frac{rx + r' y}{Q}\big)\] with $\sum_{r,r'} |c_{r,r'}| \ll (\log Q)^2$. Distributing the linear phases into $f'_2, f''_2$ as above, we see that \eqref{complex-2-avg} is bounded by 
\[
  \ll Q^2 (\log Q)^2 \sup_{r,r' \in \Z/Q\Z} \Big|\E_{x,y\in\Z/Q\Z} f_1(ax - by) f'_{2,r,r'}(bx + ay) \overline{f_1(a'x - b' y)}\overline{f''_{2,r,r'}(b'x + a'y)}\Big|.
\]
for some $1$-bounded functions $f'_{2,r,r'}, f''_{2,r,r'}$. The inner sum is an average of `Cauchy-Schwarz complexity 2' and by three standard applications of the Cauchy-Schwarz inequality it is bounded by $\Vert f_1\Vert_{U^3(\Z/Q\Z)}$. 

We have shown that \eqref{eq:linear} is bounded by $\ll Q^2 (\log Q)^2 \Vert f_1 \Vert_{U^3(\Z/Q\Z)}$. Since (see \cite[Appendix B]{green-tao-linear}) $\Vert f_1 \Vert_{U^3(\Z/Q\Z)} \ll \Vert f_1 \Vert_{U^3[M]}$, the claimed bound on $E_{\alpha, \alpha'}$ follows.

\section{The local problem}\label{local-sec}

We turn now to the discussion of Proposition \ref{prop14}. We roughly follow the treatment of the Brun sieve given in \cite[Section 8]{green-sawhney} (which, however, is very standard itself).
Proposition \ref{prop14} is an immediate consequence of the following two results, Propositions \ref{prop31} and \ref{prop32}.

Recall throughout that $w = \exp((\log N)^{1/10})$. In particular, any prime divisor of $D$ or $D'$ is $< w$. We will use $\sqrt{-1}$ to denote a square root of $-1$ in $\F_p$ (where $p \equiv 1 \md{4}$, and with $p$ being clear from context). It never matters which square root we take. 

\begin{proposition}\label{prop31}
We have 
\[ T(\Lambda^{\sharp},\Lambda^{\sharp},\Lambda^{\sharp},\Lambda^{\sharp}) = (1 + o(1)) \frac{\pi^2 N}{16} \prod_p \beta_p(N; D, D'), \] where the local factors are given as follows.
\begin{itemize}
    \item If $p \le w$ and $p \nmid DD'$, \begin{equation}\label{betap-1} \beta_p = (1 - \frac{1}{p})^{-4} \lim_{t \rightarrow \infty}p^{-3t}\# \big\{ \mathbf{x} \md{p^t} : |\mathbf{x}|^2 \equiv N \md{p^t}, p \nmid x_1x_2x_3x_4  \big\}. \end{equation}
    \item If $p \mid D$ (and similarly for $p \mid D'$) then 
    \begin{equation}\label{betap-2} \beta_p = \frac{p}{(p-1)^4} \# \big\{ \mathbf{x} \in (\F_p^{\times})^4 : |\mathbf{x}|^2 = N, x_1 + \sqrt{-1}x_2 = 0  \big\}.\end{equation} 
    \item For $p > w$, 
    \begin{equation}\label{betap-3} \beta_p = (1 - p^{-2})\sum_{j = 0}^{v_p(N)} p^{-j}, \end{equation} where $v_p(N)$ denotes the $p$-adic valuation of $N$.
\end{itemize}
\end{proposition}
\begin{proposition}\label{prop32}
Suppose $N \equiv 4 \md{24}$. With notation as above, we have
\[ \prod_p \beta_p(N; D, D') \gg \frac{1}{DD'}.\]
\end{proposition}
We leave aside the proof of Proposition \ref{prop31} for now, and first establish Proposition \ref{prop32}.
\begin{proof}
We first claim the following evaluations and estimates for the $\beta_p$ as given in \eqref{betap-1}, \eqref{betap-2}, \eqref{betap-3}:
\begin{enumerate}
    \item $\beta_2 = 8$;
    \item $\beta_3 = 3$;
    \item $\beta_p = 1 + O(p^{-2})$ for $3 < p \le w$ with $p \nmid DD'N$;
    \item $\beta_p = 1 + p^{-1} + O(p^{-2})$ for $3 < p \le w$ with $p \mid N$;
    \item $\beta_p = p^{-1} + O(p^{-2})$ for $p \mid DD'$;
    \item $\beta_p \ge 1 - p^{-2}$ for $p > w$; and
    \item $\beta_p > 0$ for all $p \ge 5$.
\end{enumerate}
We remark that only the first two of these make use of the information that $N \equiv 4 \md{24}$. The estimates are all essentially simple exercises in Hensel's lemma and elementary Gauss sum manipulations; we go through them in turn.\vspace*{10pt}

\emph{Proof of (1).} If $t \ge 3$, the odd squares mod $2^t$ are the residues $\equiv 1 \md{8}$, each of which has four square roots modulo $2^t$. Now let $x_1, x_2, x_3 \in \Z/2^t \Z$ be arbitrary odd residues, and consider the equation $x_4^2 \equiv N - x_1^2 - x_2^2 - x_3^2 \md{2^t}$. Since $N \equiv 4 \md{8}$, the RHS is $1 \md{8}$ and so, for each choice of $x_1,x_2, x_3$, there are four choices for $x_4$. It follows from \eqref{betap-1} that $\beta_2 = 2^4 \lim_{t \rightarrow \infty} 2^{-3t} \cdot 2^{3(t-1)} \cdot 4 = 8$, as claimed.\vspace*{10pt}

\emph{Proof of (2).} Let $p$ be any odd prime with $p \le w$ and $p \nmid DD'$. All solutions under consideration in \eqref{betap-1} are nonsingular and so by Hensel's lemma we have
\[ \beta_p = (1 - \frac{1}{p})^{-4} p^{-3} \# \{ \mathbf{x} \in \F_p^4 : |\mathbf{x}|^2 \equiv N \md{p}, p \nmid x_1 x_2 x_3 x_4\}.\]
In the case $p = 3$, for any $\mathbf{x} \in \F_3^4$ with $3 \nmid x_1 x_2 x_3 x_4$ we have $|\mathbf{x}|^2 \equiv 1 \md{3}$, and so item (2) follows immediately, since $N \equiv 1 \md{3}$.\vspace*{10pt}

\emph{Proof of (3) and (4).} By \eqref{betap-1} and Hensel's lemma,
\begin{equation}\label{beta-p-3-4}
p^3 (1 - \frac{1}{p})^{4}\beta_p =  \# \{ \mathbf{x} \in \F_p^4 : |\mathbf{x}|^2 \equiv N \md{p}, p \nmid x_1 x_2 x_3 x_4\}.
\end{equation}
By inclusion-exclusion, the right-hand side above is 
\[ R_4(N; p) - 4R_3(N; p) + 6 R_2(N; p) - 4R_1(N; p) + R_0(N; p),\] where $R_j(N; p)$ is the number of solutions to $x_1^2 + \cdots + x_j^2 \equiv N$ in $\F_p^j$ and $R_0(N;p) := 1_{p \mid N}$. We may evaluate the $R_j(N;p)$ using standard Gauss sum computations. Indeed, writing $G(a) := \sum_{x \in \F_p} e(ax^2/p)$, Fourier analysis on $\F_p$ gives
\[ R_j(N; p) = p^{j-1} + \frac{1}{p} \sum_{a \in \F_p^{\times}} e(-aN/p) G(a)^j.\] Since $G(a)^4 = p^2$ when $a \ne 0$, we have
\begin{equation}\label{r4n} R_4(N; p) = p^3 + 1_{p \mid N} p^2 - p.\end{equation}
For $j = 3$ we use the standard Gauss sum identities $G(a) = \legendre{a}{p} G(1)$ and $\sum_{a \in \F_p^{\times}} \legendre{a}{p} e(-aN/p) = \legendre{-N}{p} G(1)$; a short computation then yields 
\begin{equation}\label{r3n} R_3(N; p) = p^2 + p \legendre{-N}{p}.\end{equation}
Using \eqref{r4n}, \eqref{r3n} and the trivial bounds $R_2(N;p) \ll p$, $R_1(N;p) \ll 1$ and $R_0(N; p) \ll 1$, we see that the RHS of \eqref{beta-p-3-4} is $p^3 + (1_{p \mid N} - 4) p^2 + O(p)$. Items (3) and (4) then follow from \eqref{beta-p-3-4}.\vspace*{10pt}

\emph{Proof of (5).} Recall the formula \eqref{betap-2}. There are precisely $p-1$ choices for $x_1, x_2$, and for each of them we have $x_1^2 + x_2^2 = 0$, which leaves the equation $x_3^2 + x_4^2 \equiv N \md{p}$ to be solved, with $x_3 x_4 \ne 0 \md{p}$. Since $x_3^2 + x_4^2 = (x_3 + \sqrt{-1} x_4)(x_3 - \sqrt{-1} x_4)$, the number of such solutions is clearly $p + O(1)$, and item (5) follows.\vspace*{10pt}

\emph{Proof of (6).} This is immediate from \eqref{betap-3}.\vspace*{10pt}

\emph{Proof of (7).} For $p \mid DD'$, this is immediate from (5) (noting here that the primes dividing $DD'$ have size tending to infinity with $N$). For $p > w$, this is immediate from (6). The remaining cases fall under (3) and (4), where we observed the formula \eqref{beta-p-3-4}. It therefore suffices to show that, if $Q \subset \F_p^{\times}$ is the set of non-zero squares, then $Q + Q + Q + Q = \F_p$. This is immediate from the Cauchy-Davenport theorem (since $p \ge 5$).\vspace*{10pt}

With these bounds in hand, it is easy to prove the proposition. Indeed, due to the convergence of $\prod_p (1 + O(p^{-2}))$, we quickly obtain
\[ \prod_p \beta_p \gg \frac{1}{DD'} \prod_{p \mid DD'}  (1 - O(p^{-1})) \gg \frac{1}{DD'} \exp (- O ( \sum_{p \mid DD'} \frac{1}{p})) \gg \frac{1}{DD'},\] where in the last bound we used that every $p$ dividing $D$ or $D'$ is at least $(\log N)^{10}$, but there are only $2k = O(\log \log N)$ such primes.\end{proof}

Now we give the proof of Proposition \ref{prop31}. As we remarked, this is essentially a standard application of the Brun sieve.

\begin{proof}[Proof of Proposition \ref{prop31}]
Denote by $\mathscr{P}_w$ the set of primes $\le w$, and for $S \subseteq \mathscr{P}_w$, write $P_S := \prod_{p \in S} p$. By inclusion-exclusion, we have
\[ \prod_{i = 1}^4 \Lambda^{\sharp}(x_i) = \prod_{p \in \mathscr{P}_w} \big(1 - \frac{1}{p}\big)^{-4} \sum_{S \subseteq \mathscr{P}_w} (-1)^{|S|} 1_{P_S \mid x_1 x_2 x_3 x_4}, \] for all $x_1,x_2,x_3,x_4 \in [M]$.

For $\alpha \in \mathscr{S}_D$ and $\alpha' \in \mathscr{S}_{D'}$, define
\[ E(S; \alpha, \alpha') := \# \big\{ \mathbf{x} \in \Z^4 : |\mathbf{x}|^2 = N, \alpha \mid x_1 + i x_2, \alpha' \mid x_3 + ix_4, P_S \mid x_1x_2x_3x_4  \big\},\] and set 
\[ E(S) := \E_{\alpha \in \mathscr{S}_D, \alpha' \in \mathscr{S}_{D'}} E(S;\alpha, \alpha').\]
From the definition of $T$ (see Proposition \ref{gvn-nonlinear}) we have
\begin{equation}\label{t-lam-lam-full} T(\Lambda^{\sharp},\Lambda^{\sharp},\Lambda^{\sharp},\Lambda^{\sharp}) = \frac{1}{16} \big( \frac{W}{\phi(W)}\big)^4 \sum_{S \subset \mathscr{P}_w} (-1)^{|S|} E(S); \end{equation} here, the factor $\frac{1}{16}$ comes from the fact that $\Lambda^{\sharp}$ is defined on \emph{positive} integers, whereas the $x_i$ might be negative, together with the conjugation invariance of $\mathscr{S}_D$ and $\mathscr{S}_{D'}$.

We now perform a standard Brun sieve truncation at the level $t := \lceil (\log \log N)^2 \rceil$. By the Bonferroni inequalities and the bound $\prod_p (1 - \frac{1}{p})^{-1} \ll \log w$, we obtain 
\begin{equation}\label{t-lam-lam-trunc} 
T(\Lambda^{\sharp},\Lambda^{\sharp},\Lambda^{\sharp},\Lambda^{\sharp}) = \frac{1}{16} \big( \frac{W}{\phi(W)}\big)^4 \sum_{\substack{S \subset \mathscr{P}_w\\ |S| \le t}} (-1)^{|S|} E(S) + O \Big( (\log w)^4 \sum_{\substack{S \subseteq \mathscr{P}_w \\ |S| = t + 1}} E(S)\Big).\end{equation}
For the  sum over $|S| \le t$, the congruence conditions appearing in the definition of $E(S; \alpha, \alpha')$ may all be expressed as conditions modulo $q_S := [D, D', P_S]$ (where the square bracket denotes least common multiple). Note that we have $q_S \le DD' w^{t+1} = N^{o(1)}$, and so there is no issue with applying Proposition \ref{prop15} to these moduli.

Applying that result gives 
\[ E(S; \alpha, \alpha') = \pi^2 N \sigma(S; \alpha, \alpha') + O(N^{1 - \delta + o(1)}),\] where $\sigma(S; \alpha, \alpha')$ is an appropriate product of local densities (for which we will write a formula below). The quantity $\sigma(S; \alpha, \alpha')$ does not, in fact, depend on $\alpha, \alpha'$; this is because, locally at each prime $p \mid DD'$, changing $\alpha$ or $\alpha'$ corresponds to switching the choice of $\sqrt{-1} \md{p}$, a change which may be absorbed by switching the sign of $x_2$ or $x_4$ as appropriate, while leaving all other conditions in the definition of $E(S, \alpha, \alpha')$ intact.

So, we have
\begin{equation}\label{es-sigma-s} E(S) = \pi^2 N \sigma(S) + O(N^{1 - \delta}).\end{equation}
Now we introduce the following quantities for each prime $p$:
\begin{equation}\label{sig-0-p}\sigma_p^{(0)} := \lim_{t \rightarrow \infty} p^{-3t} \# \big\{ \mathbf{x} \md{p^t} : |\mathbf{x}|^2 \equiv N \md{p^t}\big\}  \end{equation}
if $p \nmid DD'$;
if $p \mid D$ then we additionally include the condition $x_1 + \sqrt{-1} x_2 \equiv 0 \md{p}$, whilst if $p \mid D'$ then we include the condition $x_3 + \sqrt{-1} x_4 \equiv 0 \md{p}$.

We define $\sigma^{(1)}_p$ analogously to $\sigma^{(0)}_p$, but including the further condition $p \mid x_1x_2x_3 x_4$, and finally we set
\begin{equation}\label{nu-definition} \nu(p) := \frac{\sigma_p^{(1)}}{\sigma_p^{(0)}},\end{equation} which one may think of as the local-at-$p$ proportion of solutions that are eliminated by sieving at $p$. 
Define also
\[ \sigma_0 := \prod_p \sigma^{(0)}_p.\]
From the definitions, we have
\begin{equation}\label{sigma-s-prod} \sigma(S) = \sigma_0 \prod_{p \in S} \nu(p).\end{equation}
We claim the following bounds on these quantities.

\begin{lemma}
We have
\begin{equation}\label{sigma-0-bd} \sigma_0 \ll  \frac{\log N}{DD'}\end{equation}
and
\begin{equation}\label{nu-p-bd} \nu(p) \ll \frac{1}{p}.\end{equation}
\end{lemma}
\begin{proof}
First suppose that $p$ is odd and $p \nmid DD'$. We claim that, in this case, 
\begin{equation}\label{sigma-0-p-1} \sigma_p^{(0)} = (1 - p^{-2}) \sum_{j = 0}^{v_p(N)} p^{-j}.  \end{equation} 
Note that we have
\begin{equation}\label{sigma-0-sigma-pn} \sigma_p^{(0)} = \sigma_p(N) := \lim_{t \rightarrow \infty} p^{-3t} \# \{ \mathbf{x} \md{p^t} : |\mathbf{x}|^2 \equiv N \md{p^t} \}.\end{equation}
Consider solutions to the `unlifted' equation $|\mathbf{x}|^2 \equiv N \md{p}$ for $\mathbf{x} \in \F_p^4$. A formula for the number of these was given in \eqref{r4n}.

Suppose first that $p \nmid N$. Then every non-zero solution to the unlifted equation is nonsingular, and so has $p^{3(t-1)}$ lifts to $\Z/p^t \Z$ by Hensel's lemma. If $p \nmid N$, it follows immediately from \eqref{r4n} that $\sigma_p(N) = 1 - p^{-2}$, and the claim \eqref{sigma-0-p-1} holds in this case.

Suppose now that $p \mid N$. Then the solution $\mathbf{x} = 0$ of the unlifted equation is singular. From \eqref{r4n}, there are $p^3 + p^2 - p - 1$ \emph{non}singular solutions, and by Hensel's lemma each of these has a unique lift to $\Z/p^t\Z$, giving a contribution of $1 + p^{-1} - p^{-2} - p^{-3} = (1 - p^{-2})(1 + p^{-1})$ to $\sigma_p(N)$. 

Now we consider the contribution from the singular solution $\mathbf{x} = 0$. If $v_p(N) = 1$, that is to say if $p^2 \nmid N$, this does not lift to $\Z/p^2\Z$ and we see that \eqref{sigma-0-p-1} holds in this case.

If $v_p(N) \ge 2$, write $\mathbf{x} = p \mathbf{y}$. The contribution to \eqref{sigma-0-sigma-pn} is then 
\[ \lim_{t \rightarrow \infty} p^{-3t} p^4 \# \{ \mathbf{y} \md{p^{t - 2}} : |\mathbf{y}|^2 \equiv N/p^2 \md{p^{t-2}}\} = p^{-2} \sigma_p(N/p^2).\]
We therefore have the recurrence
\[ \sigma_p(N) = (1 - p^{-2})(1 + p^{-1}) + p^{-2} \sigma_p(N/p^2),\] and \eqref{sigma-0-p-1} follows by induction.

Now suppose that $p \mid D$ (the case $p \mid D'$ is equivalent). We claim that, in this case,
\begin{equation}\label{sig-p0-DD} \sigma_p^{(0)} = p^{-1}(1 - p^{-1}).\end{equation}

Then, in place of \eqref{sigma-0-sigma-pn}, we have
\begin{equation}\label{sigma-0-D} \sigma_p^{(0)}  := \lim_{t \rightarrow \infty} p^{-3t} \# \{ \mathbf{x} \md{p^t} : |\mathbf{x}|^2 \equiv N \md{p^t}, x_1 + \sqrt{-1} x_2 \equiv 0 \md{p} \}.\end{equation} Since $p \mid D$, $p \nmid N$ (since we are assuming $D, N$ coprime) and therefore every solution to $|\mathbf{x}|^2 = N \md{p}$ lifts to $p^{3(t-1)}$ solutions to $|\mathbf{x}|^2 \equiv N \md{p^t}$ by Hensel's lemma. It follows that 
\[ \sigma_p^{(0)} = p^{-3}\# \{ \mathbf{x} \in \F_p^4 : |\mathbf{x}|^2 \equiv N \md{p}, x_1 + \sqrt{-1} x_2 \equiv 0 \md{p}\}.\] The system of equations here is easy to solve. We may choose $x_1$ arbitrarily, and then $x_2$ is uniquely determined, and $x_1^2 + x_2^2 \equiv 0$. The remaining equation is $x_3^2 + x_4^2 \equiv N$, which may be factored as $(x_3 + \sqrt{-1} x_4)(x_3 - \sqrt{-1} x_4) = N$ and has exactly $p-1$ solutions. The claim \eqref{sig-p0-DD} then follows.

The above analysis was for odd $p$. It is possible to evaluate $\sigma_2^{(0)}$, but for our purposes the crude estimate 
\begin{equation}\label{sigma2-crude} \sigma_2^{(0)} \ll 1\end{equation} is sufficient.
For this, it is sufficient to show that if $N \equiv 4 \md{24}$ then the number of solutions to $|\mathbf{x}|^2 \equiv N \md{2^t}$ is $\ll 2^{3t}$. We must have either (i) all $x_i$ odd or (ii) all $x_i$ even. In case (i), we can choose $x_1,x_2,x_3$ arbitrarily and then there are at most $4$ choices for $x_4$, using that an odd residue has at most $4$ square roots in $\Z/2^t\Z$. In case (ii), write $x_i = 2y_i$ and reduce to $|\mathbf{y}|^2 \equiv N/4 \md{2^{t-2}}$. Now, at least one of the $y_i$ must be odd and we can argue analogously to the previous case (with an extra, unimportant, factor of $2^4$ since the $y_i$ range $\md{2^{t-1}}$). This establishes \eqref{sigma2-crude}.

We are now ready to prove the estimate \eqref{sigma-0-bd}. Recall that $\sigma_0 = \prod_p \sigma_p^{(0)}$. Therefore, from the above estimates,
\[ \sigma_0  = \sigma_2^{(0)} \prod_{\substack{p \geq 3 \\ p \nmid DD'}} (1 - p^{-2})\big(\sum_{j = 0}^{v_p(N)} p^{-j}\big) \cdot \prod_{\substack{p \ge 3 \\ p \mid DD'}} \frac{1}{p}(1 - \frac{1}{p}) \ll \frac{1}{DD'} \prod_{p \ge 3}\big(\sum_{j = 0}^{v_p(N)} p^{-j}\big). \]
In the final product, each term is $1$ unless $p \mid N$, in which case the term is bounded by the geometric series $\sum_{j = 0}^{\infty} p^{-j} = (1 - p^{-1})^{-1}$. This final product is therefore $\ll \prod_{p \mid N} (1 - p^{-1})^{-1} \ll \log N$. The proof of \eqref{sigma-0-bd} is complete.

Now we turn to \eqref{nu-p-bd}, the upper bound for $\nu(p)$. This is trivial when $p = 2$ (since $\nu(2) \le 1$) and so we assume $p$ is odd in what follows. Recall that $\nu(p)$ is defined (in \eqref{nu-definition}) as $\sigma_p^{(1)}/\sigma_p^{(0)}$. We have already analysed $\sigma_p^{(0)}$, and it immediately follows from that analysis that 
\begin{equation}\label{sigma-0-rough} \sigma_p^{(0)} \asymp \left\{ \begin{array}{ll} 1 & p \nmid DD' \\ p^{-1} & p \mid DD' . \end{array}  \right.\end{equation}
It therefore suffices to show the upper bound
\begin{equation}\label{sigma-1-rough} \sigma_p^{(1)} \ll \left\{ \begin{array}{ll} p^{-1} & p \nmid DD' \\ p^{-2} & p \mid DD' . \end{array}  \right.\end{equation}
Recall that $\sigma_p^{(1)}$ is defined as for $\sigma_p^{(0)}$, but with the extra condition that $p \mid x_1 x_2 x_3 x_4$, thus
\begin{equation}\label{sig-1-p}\sigma_p^{(1)} := \lim_{t \rightarrow \infty} p^{-3t} \# \big\{ \mathbf{x} \md{p^t} : |\mathbf{x}|^2 \equiv N \md{p^t},\ p \mid x_1 x_2 x_3 x_4\big\}  \end{equation} when $p \nmid DD'$, and the extra condition $x_1 + \sqrt{-1} x_2 \equiv 0 \md{p}$ included when $p \mid D$, and the condition $x_3 + \sqrt{-1} x_4 \equiv 0 \md{p}$ included when $p \mid D'$.

We turn to the proof of \eqref{sigma-1-rough}. Once again, we first consider the case $p \nmid DD'$. First consider the nonsingular solutions to $|\mathbf{x}|^2 \equiv N \md{p}$ (with at least one of $x_1,\dots, x_4$ equal to $0 \md{p}$). There are $O(p^2)$ such solutions and each lifts to $p^{3(t-1)}$ solutions in $\Z/p^t\Z$ by Hensel's lemma. The contribution of these to $\sigma_p^{(1)}$ is therefore $\ll p^{-1}$, as required. The only singular solution is $\mathbf{x} = 0$. If $p^2 \nmid N$, it makes no contribution to $\sigma_p^{(1)}$. Otherwise, by an analysis very similar to the earlier one, by writing $\mathbf{x} = p\mathbf{y}$, its contribution is $p^{-2} \sigma_p(N/p^2)$, which is $\ll p^{-2}$ by the estimates we have already proven.

Finally, we consider the case $p \mid D$ (with the case $p \mid D'$ being similar. As above, since $p \nmid N$, all solutions to $|\mathbf{x}|^2 \equiv N\md{p}$ are nonsingular, and 
\[ \sigma_p^{(1)} = p^{-3} \# \big\{ \mathbf{x} \in\F_p^4 : |\mathbf{x}|^2 \equiv N \md{p}, p \mid x_1 x_2 x_3 x_4, x_1 + \sqrt{-1} x_2 \equiv 0 \md{p}\big\}.  \] A straightforward analysis then conforms the desired estimate $\sigma_p^{(1)} \ll p^{-2}$. This completes the proof of \eqref{nu-p-bd}, and hence of the lemma.
\end{proof}

We continue with the main argument. Substituting \eqref{sigma-s-prod}, \eqref{es-sigma-s} into \eqref{t-lam-lam-trunc} gives
\begin{align} \nonumber T(\Lambda^{\sharp},\Lambda^{\sharp},\Lambda^{\sharp},\Lambda^{\sharp})  =\frac{\pi^2 N}{16} & \big( \frac{W}{\phi(W)}\big)^4 \sigma_0 \sum_{\substack{S \subseteq \mathscr{P}_w \\ |S| \le t}} (-1)^{|S|} \prod_{p \in S} \nu(p) \\ &  + O \Big((\log w)^4  N \sigma_0\sum_{\substack{S \subseteq \mathcal{P}_w\\ |S| = t+1}} 
\prod_{p \in S} \nu(p)\Big) + O(N^{1 - \delta + o(1)}),\label{eq1099}\end{align} where the second error term is the contribution from the errors in \eqref{es-sigma-s}, and we noted that the number of sets $S$ is $N^{o(1)}$.
We first estimate the error term, which we do in the usual manner for the Brun sieve. By \eqref{sigma-0-bd}, \eqref{nu-p-bd} and
Mertens' theorem we have that this term is
\[ \ll \frac{N(\log N)^{O(1)}}{DD'}
\frac{1}{(t+1)!}
\Big(\sum_{p \le w} \nu(p)\Big)^{t+1} \ll \frac{N(\log N)^{O(1)}}{DD'}
\frac{(C \log\log N)^{t+1}}{(t+1)!}
\]
for some absolute constant $C$.  Recalling our choice $t = \lceil (\log \log N)^2\rceil$, one may check using Stirling's formula that this is $o(N/(DD'))$, and so contributes negligibly to the claimed asymptotic for $T(\Lambda^{\sharp},\dots,\Lambda^{\sharp})$.

Next (again in standard fashion) we extend the sum over $|S| \le t$ in the first line of \eqref{eq1099} back out to the complete sum over $S$. The error incurred in doing this is 
\[
\sum_{\substack{S \subseteq \mathcal{P}_w\\ |S| > t}}
\prod_{p \in S} \nu(p)
\le \sum_{j > t} \frac{1}{j!}
\Big(\sum_{p \le w} \nu(p)\Big)^j 
\ll e^{-(\log \log N)^2},
\]
which is again acceptable. Summarising, we have shown that 
\[ T(\Lambda^{\sharp},\Lambda^{\sharp},\Lambda^{\sharp},\Lambda^{\sharp}) = 
\frac{\pi^2 N}{16}\Big(\frac{W}{\phi(W)}\Big)^4 \sigma_0 \prod_{p \le w}(1-\nu(p)) + o\Big(\frac{N}{DD'}\Big).\]
The main term here is
\[ \frac{\pi^2 N}{16} \prod_{p \le w}
\Big(1-\frac{1}{p}\Big)^{-4}(\sigma_p^{(0)}-\sigma_p^{(1)})
\prod_{p > w} \sigma_p^{(0)}.\]
To conclude the proof of Proposition \ref{prop31}, it therefore suffices to establish that 
\begin{equation}\label{betap-sigmap}  \beta_p = \left\{ \begin{array}{ll} (1 - \frac{1}{p})^{-4} (\sigma_p^{(0)} - \sigma_p^{(1)}) & p \le w \\ \sigma_p^{(0)} & p > w,  \end{array}   \right.  \end{equation} with the $\beta_p$ as given in \eqref{betap-1}, \eqref{betap-2} and \eqref{betap-3}.

In the case $p \le w$ and $p \nmid DD'$, this is immediate from the definitions of $\sigma_p^{(0)}$, $\sigma_p^{(1)}$ and $\beta_p$ (which are  \eqref{sigma-0-D}, \eqref{sig-1-p} and \eqref{betap-1} respectively).

In the case $p \mid D$ (or $p \mid D'$), it follows from the definitions that 
\[ \sigma_p^{(0)} - \sigma_p^{(1)} = \lim_{t \rightarrow \infty} p^{-3t} \# \big\{\mathbf{x} \md{p^t} : |\mathbf{x}|^2 \equiv N \md{p^t}, x_1 + \sqrt{-1} x_2 \equiv 0 \md{p}, p \nmid x_1 x_2x_3x_4   \big\}.\] To deduce \eqref{betap-sigmap} in this case, we note once again that in the case $t = 1$ all solutions are nonsingular, so we may apply Hensel's lemma to obtain the form for $\beta_p$ given in \eqref{betap-2}.

The case $p > w$ is immediate from \eqref{sigma-0-p-1}.
\end{proof}

\section{Finding many representations}\label{sec4}

In this section we briefly remark on the (minor) modifications necessary to show that the number of representations of $N$ ($\equiv 4 \md{24}$) as $p_1^2 + p_2^2 + p_3^2 + p_4^2$ is $\gg N(\log N)^{-C}$. The basic observation is that the main analysis of the paper only made use of one choice of $D, D'$, but we can use any choice satisfying conditions (1), (2) and (3) on the first page. In fact, it is simple to see that item (3) can be relaxed to $D, D' \le \exp( (\log N)^{\eta})$ for some small positive $\eta > 0$.

From each fixed $D, D'$ we obtained (after removing the von Mangoldt weights and the trivial contributions from proper prime powers) $\gg \frac{N}{DD' (\log N)^4}$ representations of $N$ as $p_1^2 + p_2^2 + p_3^2 + p_4^2$. However, we must worry about multiplicity. Writing $w(p_1,p_2,p_3,p_4)$ for the multiplicity with which a given tuple occurs (that is, the number of different $D, D'$ which give rise to it), the analysis of this paper gives
\[ \sum_{p_1^2 + p_2^2 + p_3^2 + p_4^2 = N} w(p_1,p_2,p_3, p_4) \gg N (\log N)^{-4}\sum_{(D, D') \in \mathscr{D}}\frac{1}{DD'},\] where $\mathscr{D}$ denotes the pairs $D, D'$ satisfying 
\begin{enumerate}
    \item $D, D'$ are coprime and $(DD', N) = 1$;
 \item each of $D$, $D'$ is a product of $k$ distinct primes $p$, each of which is congruent to $1 \md{4}$ and at least $(\log N)^{10}$; and
 \item $D, D' \le \exp((\log N)^{\eta})$.
\end{enumerate}
Denoting by $\mathscr{R}$ the set of tuples $(p_1,p_2,p_3,p_4)$ with $p_1^2 + p_2^2 + p_3^2 + p_4^2 = N$, it follows from the Cauchy--Schwarz inequality that 
\begin{equation}\label{cauchy-reps} |\mathscr{R}| \cdot \sum_{p_1^2 + p_2^2 + p_3^2 + p_4^2 = N}w(p_1,p_2,p_3,p_4)^2  \gg N^2(\log N)^{-8} \big( \sum_{(D,D') \in \mathscr{D}} \frac{1}{DD'}\big)^2.\end{equation}
We first give an upper bound for the square mean here. A representation associated to a given choice of $D, D'$ will have $D \mid p_1^2 + p_2^2$ and $D' \mid p_3^2 + p_4^2$. Therefore 
\[ w(p_1,p_2,p_3,p_4) \le \tau(p_1^2 + p_2^2) \tau (p_3^2 + p_4^2).\]
However we have
\[ \sum_{x_1^2 + x_2^2 + x_3^2 + x_4^2 = N} \tau(x_1^2 + x_2^2)^2 \tau (x_3^2 + x_4^2)^2 = \sum_{n + n' = N} r(n) r(n') \tau(n)^2 \tau(n')^2 \ll \sum_n \tau(n)^3 \tau(N - n)^3.\] By the Cauchy--Schwarz inequality, this is $\ll \sum_{n \le N} \tau(n)^6$, which is bounded by $N (\log N)^{2^6 - 1}$ by standard estimates for moments of the divisor function.

Consequently, \eqref{cauchy-reps} implies that 
\begin{equation}\label{r-lower} |\mathscr{R}| \gg N (\log N)^{-O(1)} \big( \sum_{(D,D') \in \mathscr{D}} \frac{1}{DD'}\big)^2.\end{equation}
The remaining task is to obtain a lower bound for the sum over $D, D'$. 

Denote by $\mathscr{P}$ the set of primes that are $1 \md{4}$ and lie in the range $(\log N)^{10} \le p \le \exp((\log N)^{\eta}/k)$ and do not divide $N$. Mertens' second estimate (for primes $\equiv 1 \md{4}$) implies that
\begin{equation}\label{sum-over-p} L := \sum_{p \in \mathscr{P}} \frac{1}{p} \gg \log \log N.\end{equation} Here, in asserting the right-hand inequality, the contribution from primes dividing $N$ is trivially bounded by 
\[ \le \sum_{\substack{p \mid N \\ p \ge (\log N)^{10}}} \frac{1}{p} \le \frac{\omega(N)}{(\log N)^{10}} = o(1).\]
Raising to the power $2k$, \eqref{sum-over-p} implies that 
\begin{equation}\label{sum-over-pk} \sum_{\substack{p_1,\dots, p_{2k} \in \mathscr{P} \\ p_1,\dots, p_{2k} \operatorname{distinct}}} \frac{1}{p_1 \dots p_{2k}} \ge (1 - o(1))L^{2k} \ge (c \log \log N)^{2k}.\end{equation} Here, the contribution from tuples with some $p_i = p_j$ is easily seen to be negligible: it is bounded above by
\[ \binom{2k}{2} L^{2k - 2} \sum_{p \in \mathscr{P}} \frac{1}{p^2} \ll k^2 L^{2k} (\log N)^{-10} = o(L^{2k}).\]
Now we have 
\[\sum_{(D,D') \in \mathscr{D}} \frac{1}{DD'} \ge \frac{1}{(k!)^2} \sum_{\substack{p_1,\dots, p_{2k} \in \mathscr{P} \\ p_1,\dots, p_{2k} \operatorname{distinct}}} \frac{1}{p_1 \dots p_{2k}},\] and so from \eqref{sum-over-pk}, the inequality $k! \le k^k$ and the fact that $k \sim C_0 \log \log N$ we have
\[ \sum_{(D,D') \in \mathscr{D}} \frac{1}{DD'} \gg (\log N)^{-O(1)}.\] Substituting in to \eqref{r-lower} gives $|\mathscr{R}| \gg N(\log N)^{-O(1)}$, as claimed.

\appendix 

\section{Standard divisor estimates}\label{appA}

In this appendix we establish the bound
 \begin{equation}\label{main-appa-bd} \sum_{n,n' : Dn + D'n' = N} r(n) r(n')^2 \ll \frac{N}{DD'} (\log N)^7,\end{equation} which we used in the proof of Proposition \ref{gvn-nonlinear}. We use $r(n) \le 4 \tau(n)$ and the inequality $ab^2 \le a^3 + b^3$ to see that this is bounded by
\begin{equation}\label{div-sum} \ll \sum_{\substack{n \le N/D \\ Dn \equiv N \md{D'}}} \tau(n)^3  \end{equation} plus a similar term with the dashes swapped. 
We claim that if $(a,q)=1$ and $q \le X^{1/8}$ then
\begin{equation}\label{tau-cubed-prog}
\sum_{\substack{n \le X\\ n \equiv a \md{q}}} \tau(n)^3 \ll \frac{X}{q}(\log X)^7.
\end{equation}
Applying this with $X=N/D$, $q=D'$ and $a=D^{-1}N$, which is permissible
since $(DD',N)=1$, $(D,D')=1$ and $D' \le (N/D)^{1/8}$, we obtain the desired bound on \eqref{div-sum}.

It remains to prove the claimed bound \eqref{tau-cubed-prog}. For this we could simply quote (for example) \cite[Theorem 1]{shiu}, but we give a direct argument.

First note that $\tau(n)^3 \le \tau_8(n)$, where $\tau_j(n)$ denotes the number of ways of writing $n$ as a product $d_1 \cdots d_j$ of $j$ positive integers. This inequality follows by multiplicativity and the inequality $(r+1)^3 \le \binom{r+7}{7}$ for $r \ge 0$, using that $\tau(p^r)^3 = (r + 1)^3$ and $\tau_8(p^r) = \binom{r+7}{7}$.

Therefore the left-hand side of \eqref{tau-cubed-prog} is bounded by 
\[ \sum_{\substack{d_1,\dots,d_8 \ge 1\\ d_1 \cdots d_8 \le X\\ d_1 \cdots d_8 \equiv a \md{q}}} 1. \]
By symmetry, we may assume (at the loss of a factor at most 8) that $d_8$ is the largest of the $d_i$. Writing $d := d_1 \cdots d_7$, we therefore have $d \le X^{7/8}$. The above is therefore bounded by
\[ \ll \sum_{\substack{d \le X^{7/8}\\(d,q)=1}} \tau_7(d) \sum_{\substack{m \le X/d\\ m \equiv \overline{d}a \md{q}}} 1,\]
where $\overline{d}$ denotes the inverse of $d$ modulo $q$. The inner sum is $\ll X/(dq)$ (since $d \le X^{7/8}$ and $q \le X^{1/8}$), and so the left-hand side of \eqref{tau-cubed-prog} is
\[ \ll \frac{X}{q} \sum_{d \le X^{7/8}} \frac{\tau_7(d)}{d} \ll \frac{X}{q}\Big(\sum_{m \le X} \frac{1}{m}\Big)^7\ll \frac{X}{q}(\log X)^7.\]
This concludes the proof.

\bibliographystyle{amsplain0}
\bibliography{4primesquares.bib}

\end{document}